\documentclass[12pt,twoside]{article}

\usepackage{graphicx}
\usepackage{amsfonts,amsbsy,amssymb,amsmath,amsthm,mathtools}
\allowdisplaybreaks
\usepackage{cite}
\usepackage{float}
\usepackage{caption}
\usepackage{graphics}
\usepackage{xcolor}
\usepackage{hyperref}
\usepackage{subfigure}
\usepackage{enumerate}
\usepackage{enumitem}
\usepackage{palatino}
\usepackage{tikz}
\usetikzlibrary{positioning}

\newtheorem{theorem}{Theorem}[section]
\newtheorem{remark}[theorem]{Remark}
\newtheorem{example}[theorem]{Example}
\newtheorem{lemma}[theorem]{Lemma}
\newtheorem{corollary}[theorem]{Corollary}
\newtheorem{definition}[theorem]{Definition}
\newtheorem{proposition}[theorem]{Proposition}

\newtheorem{conjecture}{Conjecture}
\newtheorem{question}{Question}

\newcommand{\bea}{\begin{eqnarray}}
\newcommand{\eea}{\end{eqnarray}}
\newcommand{\beq}{\begin{eqnarray*}}
\newcommand{\eeq}{\end{eqnarray*}}
\newcommand{\be}{\begin{equation}}
\newcommand{\ee}{\end{equation}}
\newcommand{\ben}{\begin{enumerate}}
\newcommand{\een}{\end{enumerate}}
\def\bd{\begin{definition}}
\def\ed{\end{definition}}
\def\bqu{\begin{question}}
\def\equ{\end{question}}
\def\bcc{\begin{conjecture}}
\def\ecc{\end{conjecture}}
\def\bt{\begin{theorem}}
\def\et{\end{theorem}}
\def\bl{\begin{lemma}}
\def\el{\end{lemma}}
\def\bc{\begin{corollary}}
\def\ec{\end{corollary}}
\def\bp{\begin{proposition}}
\def\ep{\end{proposition}}
\def\bx{\begin{example}}
\def\ex{\end{example}}
\def\br{\begin{remark}}
\def\er{\end{remark}}

\hypersetup{colorlinks=true,linkcolor=black,citecolor=black,urlcolor=black}
\tikzset{vertex/.style={circle,fill=black,draw=black,inner sep=2.5pt},edge/.style={draw=black,line width=1.15pt},graphlabel/.style={font=\small}}

\begin{document}

\title{Twin compression for metric and upper dimension of graphs}

\author{M. Aijaz$^{a}$, S. Pirzada$^{b}$, Shahnawaz A. Rather$^{c}$\\
$^{a}${\em Government Degree College for Women Baramulla, Jammu and Kashmir, India}\\
$^{b}${\em University of Kashmir, Srinagar, Jammu and Kashmir, India}\\
$^{c}${\em Government Degree College Baramulla, Jammu and Kashmir, India}\\
$^{a}$\text{ahaijaz99@gmail.com}; \hskip 5mm $^{b}$\text{pirzadasd@kashmiruniversity.ac.in}\\
$^{c}$\text{nawazcuj@gmail.com}}

\date{}

\pagestyle{myheadings}
\markboth{Aijaz, Pirzada, Rather}{Twin compression for metric and upper dimension of graphs}
\maketitle

\noindent{\footnotesize \bf Abstract.}
Let $G$ be a finite simple connected graph, and let $C_1,\ldots,C_q$ be its distance-similarity classes. We develop a twin-compression approach to the metric dimension $\dim(G)$ and upper dimension $\dim^{+}(G)$ of $G$ by separating the forced contribution $b(G)=|V(G)|-q$ from the remaining resolving conditions. These conditions are encoded by a twin activation clutter $\mathcal K(G)$, whose transversals correspond to resolving sets and whose minimal transversals characterize minimal resolving sets. Consequently, we establish
$\dim(G)=b(G)+\tau(\mathcal K(G))$ and $\dim^{+}(G)=b(G)+\tau^{+}(\mathcal K(G)),$ where $\tau$ and $\tau^{+}$ denote the minimum and maximum cardinalities of minimal transversals, respectively. In particular, $\dim(G)=\dim^{+}(G)$ if and only if $\mathcal K(G)$ is unmixed. We further obtain bounds in terms of the effective kernel order, exact results for graphs with at most one singleton distance-similarity class, a classification for effective kernel order four, generating functions for resolving sets, an omission-set characterization of unmixedness, and multiplicity-invariant formulas for twin blow-up families.

\vskip 3mm

\vskip 3mm


\noindent{\footnotesize Corresponding author: S. Pirzada}
\section{Introduction}

Throughout the paper, graphs are finite, simple and connected, and have order at least two. For a graph $G=(V,E)$ and vertices $u,v\in V(G)$, let $d_G(u,v)$ denote the graph distance between $u$ and $v$; the subscript is omitted when the graph is clear. We write $N_G(v)$ and $N_G[v]$ for the open and closed neighborhoods of $v$, respectively.

Let $W=\{w_1,\ldots,w_k\}\subseteq V(G)$ be ordered. The \emph{metric representation} of a vertex $v$ with respect to $W$ is
\[
r(v\mid W)=\bigl(d(v,w_1),\ldots,d(v,w_k)\bigr).
\]
A set $W$ is a \emph{resolving set} if distinct vertices have distinct metric representations with respect to $W$. A resolving set is \emph{minimal} if none of its proper subsets is resolving. A resolving set of minimum cardinality is a \emph{metric basis}, and its cardinality is the \emph{metric dimension} $\dim(G)$. A minimal resolving set of maximum cardinality is an \emph{upper basis}, and its cardinality is the \emph{upper dimension} $\dim^{+}(G)$. Metric dimension was introduced independently by Slater \cite{Slater1975} and Harary and Melter \cite{HararyMelter1976}, while upper dimension was introduced by Chartrand, Poisson and Zhang \cite{ChartrandPoissonZhang2000}. Surveys and applications of metric dimension can be found in \cite{Nazar2025,Tillquist2023}, with classical motivations including landmark placement, robot navigation and network verification \cite{Khuller1996,SeboTannier2004}.

The parameters $\dim(G)$ and $\dim^{+}(G)$ are the minimum and maximum sizes of minimal resolving sets.  Their equality is therefore a structural question about the family of minimal resolving sets \cite{AliHussain2025,Garijo2013,Shams2022,PirzadaAijaz2021}.

A useful way to view resolving sets is through hypergraphs. For distinct $u,v\in V(G)$, define the \emph{resolving neighborhood}
\[
R_G(u,v)=\{x\in V(G):d(x,u)\neq d(x,v)\}.
\]
A \emph{hypergraph} is a pair $\mathcal H=(X,\mathcal E)$, where $X$ is a finite vertex set and $\mathcal E$ is a family of nonempty subsets of $X$, called the \emph{edges} of $\mathcal H$. A \emph{transversal} (or hitting set) of $\mathcal H$ is a set $T\subseteq X$ meeting every edge, and it is \emph{minimal} if no proper subset of $T$ is a transversal. A hypergraph is a \emph{clutter} if no edge properly contains another, and it is \emph{unmixed} if all of its minimal transversals have the same cardinality. We write $\tau(\mathcal H)$ for the minimum transversal cardinality and $\tau^{+}(\mathcal H)$ for the maximum cardinality of a minimal transversal, with $\tau(\mathcal H)=\tau^{+}(\mathcal H)=0$ when $\mathcal H$ has no edges.

A set $W\subseteq V(G)$ resolves $G$ if and only if $W\cap R_G(u,v)\neq\varnothing$ for every unordered pair $\{u,v\}$.  Hence resolving sets are transversals of the hypergraph of resolving neighborhoods.  Bergougnoux, Defrain and Mc Inerney \cite{Bergougnoux2025} showed that enumerating minimal resolving sets is equivalent, in enumeration complexity, to enumerating minimal hypergraph transversals.  Here we compress this transversal system using the distance-similarity partition.

The second ingredient is distance similarity. Distinct vertices $u,v$ are \emph{distance similar} if
\[
d(u,x)=d(v,x)\qquad\text{for every }x\in V(G)\setminus\{u,v\}.
\]
Distance similarity is an equivalence relation. Two adjacent vertices $u,v$ with $N[u]=N[v]$ are called \emph{true twins}, while two nonadjacent vertices with $N(u)=N(v)$ are called \emph{false twins}. Two vertices are distance similar precisely when they are true twins or false twins. Hence the distance-similarity classes are exactly the true-twin and false-twin classes. Let $\mathcal C(G)=\{C_1,\ldots,C_q\}$ and put $m_i=|C_i|$.

The compression starts from the following occupancy property, see \cite{PirzadaAijazRedmondAKCE2020,PirzadaAijazRedmondDML2020}.

\begin{theorem}\label{thm:twin-occupancy}
If $W$ is a resolving set of $G$, then $|W\cap C_i|\geq |C_i|-1$ for $1\leq i\leq q$. Equivalently, a resolving set omits at most one vertex from each distance-similarity class. In particular,
\[
\dim(G)\geq\sum_{i=1}^{q}(m_i-1)=|V(G)|-q.
\]
\end{theorem}

The inequality in Theorem \ref{thm:twin-occupancy} is sharp in an important special case. When every distance-similarity class is non-singleton, every minimal resolving set has the same cardinality, namely $|V(G)|-q$ \cite{Abbas2019,PirzadaAijazRedmondDML2020}. Thus the difficulty begins when singleton classes are present: the forced contribution from the non-singleton classes is no longer sufficient to describe all minimal resolving sets.

A minimal resolving set may also contain an entire non-singleton distance-similarity class.

\begin{example}\label{ex:saturation}
Let $G_0$ have $V(G_0)=\{a,b,c,x,y\}$ and $E(G_0)=\{ab,bx,by,cx,cy\}$. The vertices $x$ and $y$ are false twins. The minimal resolving sets are $\{a,x\},\{a,y\},\{c,x\},\{c,y\}$ and $\{b,x,y\}$. Thus $\dim(G_0)=2$ and $\dim^{+}(G_0)=3$, and the upper basis $\{b,x,y\}$ contains the whole twin class $\{x,y\}$.
\end{example}

Accordingly, each class is assigned an active or inactive state.  An inactive non-singleton class contributes $m_i-1$ vertices and leaves one representative outside the set, while an active non-singleton class is taken in full.  A singleton class is active precisely when it is selected.  Thus activation contributes one vertex beyond the forced term.

We separate the contribution forced by distance-similarity classes from the remaining resolving conditions and encode the latter by an activation clutter.

The resulting clutter $\mathcal K(G)$ records which classes must be active to distinguish the omitted representatives.  Resolving sets correspond to its transversals, and minimal resolving sets to its minimal transversals.  In particular,
\[
\dim(G)=|V(G)|-q+\tau(\mathcal K(G)),\qquad
\dim^{+}(G)=|V(G)|-q+\tau^{+}(\mathcal K(G)).
\]
Thus $\dim(G)=\dim^{+}(G)$ exactly when $\mathcal K(G)$ is unmixed.  We also derive generating functions, treat the cases with zero or one singleton class, classify the case $h(G)=4$, and introduce omission sets, which give a general criterion for deciding whether $\mathcal K(G)$ is unmixed.  The class-level structure is also unchanged when existing twin multiplicities vary.

\section{Twin-Compressed Resolving Structure}\label{sec:structure}

Put $\mathsf N=\{i:m_i\geq2\}$ and $\mathsf U=\{i:m_i=1\}$, and define the forced twin contribution by
\begin{equation}\label{eq:baseline}
 b(G)=\sum_{i=1}^{q}(m_i-1)=|V(G)|-q.
\end{equation}
For distinct classes $C_i$ and $C_j$, the distance $d(x,y)$ is independent of the choices $x\in C_i$ and $y\in C_j$, and we denote this common value by $d(C_i,C_j)$.  If $i\in\mathsf N$, let $\varepsilon_i=d(x,x')$ for distinct $x,x'\in C_i$.  Thus $\varepsilon_i=1$ when $C_i$ is a true-twin class and $\varepsilon_i=2$ when it is a false-twin class.

\begin{definition}\label{def:core-profile}
For $i\in[q]=\{1,\ldots,q\}$, the \emph{non-singleton core profile} of $C_i$ is $\sigma(i)=\bigl(\delta_i(k)\bigr)_{k\in\mathsf N}$, where
\[
 \delta_i(k)=
 \begin{cases}
  \varepsilon_i, & i=k,\\
  d(C_i,C_k), & i\neq k.
 \end{cases}
\]
The first case can occur only when $i\in\mathsf N$.
\end{definition}

The profile $\sigma(i)$ records the distances from a possible omitted representative of $C_i$ to the non-singleton classes.  Hence two omitted representatives can fail to be distinguished by this part only when their core profiles agree.

\begin{definition}\label{def:normal-form}
Let $A\subseteq[q]$.  For each $i\in\mathsf N\setminus A$, choose a vertex $x_i\in C_i$ to be omitted and write $\omega=(x_i)_{i\in\mathsf N\setminus A}$.  Define
\begin{equation}\label{eq:S-A-omega}
 S(A,\omega)=
 \bigcup_{i\in\mathsf N\setminus A}\bigl(C_i\setminus\{x_i\}\bigr)
 \ \cup\!
 \bigcup_{i\in\mathsf N\cap A}C_i
 \ \cup\!
 \bigcup_{i\in\mathsf U\cap A}C_i.
\end{equation}
An index $i\in A$ is called \emph{active}.  Thus an active non-singleton class is saturated, whereas an active singleton class is selected.
\end{definition}

Every set in \eqref{eq:S-A-omega} satisfies
\begin{equation}\label{eq:normal-size}
 |S(A,\omega)|=b(G)+|A|.
\end{equation}

\begin{proposition}\label{prop:normal-form}
Let $W\subseteq V(G)$ satisfy $|W\cap C_i|\geq m_i-1$ for every $i\in\mathsf N$, and set $A(W)=\{i\in[q]:C_i\subseteq W\}$. For each $i\in\mathsf N\setminus A(W)$, let $x_i$ be the unique vertex of $C_i\setminus W$, and put $\omega_W=(x_i)_{i\in\mathsf N\setminus A(W)}$. Then $W=S(A(W),\omega_W)$, and this representation is unique. In particular, every resolving set has a unique form $S(A,\omega)$, with $|W|=b(G)+|A|$.
\end{proposition}

\begin{proof}
For $i\in\mathsf N$, if $C_i\nsubseteq W$, then the hypothesis $|W\cap C_i|\geq m_i-1$ forces $|W\cap C_i|=m_i-1$. Therefore $C_i\setminus W=\{x_i\}$ for a unique $x_i\in C_i$. Thus $W=S(A(W),\omega_W).$ 
The set $A(W)$ is determined by the classes contained entirely in $W$, and for each $i\in\mathsf N\setminus A(W)$ the vertex $x_i$ is uniquely determined by $C_i\setminus W$. Thus the representation is unique.

If $W$ is resolving, Theorem~\ref{thm:twin-occupancy} gives the required hypothesis. Finally, every non-singleton class contributes $m_i-1$ vertices, and each active class contributes one additional vertex. Hence
\[
|W|=b(G)+|A(W)|.
\]
\end{proof}

We next characterize the active sets that yield resolving sets.

\begin{definition}\label{def:collision}
A pair $\{i,j\}\subseteq[q]$ is a \emph{core collision} if $\sigma(i)=\sigma(j)$. For a core collision, define $D(i,j)=\{k\in\mathsf U\setminus\{i,j\}: d(C_k,C_i)\neq d(C_k,C_j)\}$, and let its \emph{activation support} be
\begin{equation}\label{eq:activation-support}
F_{ij}=\{i,j\}\cup D(i,j).
\end{equation}
\end{definition}

If $i$ and $j$ are both inactive and $\sigma(i)=\sigma(j)$, the omitted representatives can be distinguished only by an active singleton class indexed by $D(i,j)$.  Thus any admissible active set must meet $F_{ij}$.

\begin{definition}\label{def:activation-clutter}
Let $\mathcal H_{\rm act}(G)=\bigl([q], \{F_{ij}:\sigma(i)=\sigma(j),\ i<j\}\bigr)$. The \emph{twin activation clutter} $\mathcal K(G)$ is obtained from $\mathcal H_{\rm act}(G)$ by deleting duplicate edges and every edge that properly contains another edge.
\end{definition}

\begin{theorem}
\label{thm:min-edge-three}
If $\{i,j\}$ is a core collision, then $|F_{ij}|\geq3$. Consequently, every edge of $\mathcal H_{\rm act}(G)$, and hence every edge of $\mathcal K(G)$, has cardinality at least $3$.
\end{theorem}

\begin{proof}
Let $\{i,j\}$ be a core collision.  Since $F_{ij}=\{i,j\}\cup D(i,j)$, it is enough to show that $D(i,j)\neq\varnothing$.

On the contrary, assume that $D(i,j)=\varnothing$ and choose $u\in C_i$ and $v\in C_j$.  Let $x\in V(G)\setminus\{u,v\}$, say $x\in C_k$.

If $k\notin\{i,j\}$ and $k\in\mathsf N$, then $\sigma(i)=\sigma(j)$ gives $d(C_i,C_k)=d(C_j,C_k)$ and hence $d(u,x)=d(v,x)$. If $k\notin\{i,j\}$ and $k\in\mathsf U$, the same conclusion follows from $D(i,j)=\varnothing$.

If $x\in C_i\setminus\{u\}$, then $i\in\mathsf N$, and equality of the $i$th coordinates of $\sigma(i)$ and $\sigma(j)$ gives
\[
 d(u,x)=\varepsilon_i=d(C_j,C_i)=d(v,x).
\]
The case $x\in C_j\setminus\{v\}$ is analogous.  Thus $d(u,x)=d(v,x)$ for every $x\in V(G)\setminus\{u,v\}$, so $u$ and $v$ are distance similar, contrary to $C_i\neq C_j$.  Therefore $D(i,j)\neq\varnothing$ and hence $|F_{ij}|\geq3$.

The final assertion follows from the definitions of $\mathcal H_{\rm act}(G)$ and $\mathcal K(G)$.
\end{proof}

Put $\displaystyle X(G)=\bigcup_{E\in\mathcal K(G)}E$ and $h(G)=|X(G)|$, with $h(G)=0$ when $\mathcal K(G)$ is empty.  We call $h(G)$ the \emph{effective kernel order}; it is the number of class indices appearing in at least one edge of $\mathcal K(G)$.

The normal form now reduces the resolving condition to a transversal condition on the class indices.

\begin{theorem}\label{thm:compression}
Let $G$ be a finite simple connected graph, let $A\subseteq[q]$ and let $\omega=(x_i)_{i\in\mathsf N\setminus A}$ be an omission choice. Then
\begin{enumerate}[label=\textnormal{(\roman*)}]
\item $S(A,\omega)$ resolves $G$ if and only if $A$ is a transversal of $\mathcal K(G)$.

\item Every resolving set of $G$ has a unique representation $S(A,\omega)$ with $A$ a transversal of $\mathcal K(G)$.

\item $S(A,\omega)$ is minimal resolving if and only if $A$ is a minimal transversal of $\mathcal K(G)$.

\item For each transversal $A$, there are exactly $\displaystyle \prod_{i\in\mathsf N\setminus A}m_i$ resolving sets with active set $A$. If $A$ is minimal, all of them are minimal resolving sets.
\end{enumerate}
\end{theorem}

\begin{proof}
Since $\mathcal K(G)$ is obtained from $\mathcal H_{\rm act}(G)$ by removing repeated edges and edges properly containing others, the two hypergraphs have the same transversals.

Set $S=S(A,\omega)$.  For each inactive class $C_i$, let $y_i$ denote the unique vertex of $C_i$ not contained in $S$.  Thus $y_i=x_i$ when $i\in\mathsf N$, while for $i\in\mathsf U$ it is the unique vertex of $C_i$.  Any pair containing a vertex of $S$ is distinguished by that vertex, so it remains only to consider pairs $y_i,y_j$ with $i,j\notin A$.

If $\sigma(i)\neq\sigma(j)$, then some $k\in\mathsf N$ satisfies $\delta_i(k)\neq\delta_j(k)$.  Since $S\cap C_k\neq\varnothing$, any vertex of $S\cap C_k$ distinguishes $y_i$ and $y_j$.

Now, suppose that $\sigma(i)=\sigma(j)$.  No vertex from a non-singleton class distinguishes $y_i$ and $y_j$.  A selected singleton vertex in $C_k$, with $k\notin\{i,j\}$, distinguishes them exactly when $k\in D(i,j)$.  Since $i,j\notin A$, the pair $y_i,y_j$ is distinguished by $S$ precisely when $A\cap F_{ij}\neq\varnothing$.

Thus $S$ resolves $G$ if and only if $A$ meets every activation support $F_{ij}$, that is, if and only if $A$ is a transversal of $\mathcal H_{\rm act}(G)$, equivalently of $\mathcal K(G)$.  This proves \textnormal{(i)}.

Part \textnormal{(ii)} follows from Proposition~\ref{prop:normal-form} together with \textnormal{(i)}.

For \textnormal{(iii)}, first suppose that $A$ is a minimal transversal and let $v\in S$.  If $v$ belongs to an inactive non-singleton class $C_i$, then $S\setminus\{v\}$ omits two vertices from $C_i$.  These vertices are distance similar and cannot be distinguished by the remaining set.

If $v$ belongs to an active class $C_i$, removing $v$ changes the active set from $A$ to $A\setminus\{i\}$.  Since $A$ is a minimal transversal, $A\setminus\{i\}$ is not a transversal of $\mathcal K(G)$ and by \textnormal{(i)}, the resulting set is not resolving.  Hence $S$ is minimal.

Conversely, suppose that $S$ is minimal resolving.  If $A$ were not a minimal transversal, then $A\setminus\{i\}$ would still be a transversal for some $i\in A$.  Removing the unique vertex of $C_i$ when $i\in\mathsf U$, or any one vertex of $C_i$ when $i\in\mathsf N$, would then give a resolving set with active set $A\setminus\{i\}$, a contradiction.  Thus $A$ is a minimal transversal.

Finally, for fixed $A$, the only choices are the omitted vertices $x_i\in C_i$ for $i\in\mathsf N\setminus A$.  These choices are independent, giving $\displaystyle \prod_{i\in\mathsf N\setminus A}m_i$ possibilities.  The last assertion follows from \textnormal{(iii)}.
\end{proof}

\begin{corollary}
\label{cor:dimension-formulas}
For every finite simple connected graph $G$,
\[
 \dim(G)=b(G)+\tau(\mathcal K(G)) \text{ and } \dim^{+}(G)=b(G)+\tau^{+}(\mathcal K(G)).
\]
In particular, $\dim(G)=\dim^{+}(G)$ if and only if $\mathcal K(G)$ is unmixed.
\end{corollary}

For the saturation graph $G_0$ of Example~\ref{ex:saturation}, the activation clutter is $\mathcal K(G_0)=\bigl\{\{1,2,4\},\{2,3,4\}\bigr\}$. Its minimal transversals are $\{2\}$, $\{4\}$ and $\{1,3\}$, so $\tau(\mathcal K(G_0))=1$ and $\tau^{+}(\mathcal K(G_0))=2$. Corollary~\ref{cor:dimension-formulas} therefore recovers $\dim(G_0)=2$ and $\dim^{+}(G_0)=3$. We return to this graph in Example~\ref{ex:omission-sets}, where the same difference is interpreted through maximal omission sets.

The same correspondence also gives the size distribution of resolving sets.  Let $\mathcal R(G)$ and $\mathcal M(G)$ denote the families of all resolving sets and all minimal resolving sets, respectively, and define $\displaystyle \mathfrak R_G(z)=\sum_{W\in\mathcal R(G)}z^{|W|}$ and $\displaystyle \mathfrak M_G(z)=\sum_{W\in\mathcal M(G)}z^{|W|}$. Let $\operatorname{Tr}(\mathcal K(G))$ and $\operatorname{Tr}_{\min}(\mathcal K(G))$ denote the families of transversals and minimal transversals of $\mathcal K(G)$, respectively. For $A\subseteq[q]$, put $w(A)=\prod_{i\in\mathsf N\setminus A}m_i.$

\begin{theorem}\label{thm:enumerator}
For every finite simple connected graph $G$, $\displaystyle \mathfrak R_G(z)=z^{b(G)}\sum_{A\in\operatorname{Tr}(\mathcal K(G))}w(A)z^{|A|}$ and $\displaystyle \mathfrak M_G(z)=z^{b(G)}\sum_{A\in\operatorname{Tr}_{\min}(\mathcal K(G))}w(A)z^{|A|}$. In particular, $\mathfrak M_G(1)$ is the number of minimal resolving sets of $G$.
\end{theorem}

\begin{proof}
Fix a transversal $A$ of $\mathcal K(G)$. By Theorem~\ref{thm:compression}, the resolving sets with active set $A$ are obtained by choosing one omitted vertex from each $C_i$ with $i\in\mathsf N\setminus A$. Hence there are $w(A)$ such sets, each of size $b(G)+|A|$.

Summing over all transversals gives the formula for $\mathfrak R_G(z)$, and restricting to minimal transversals gives the formula for $\mathfrak M_G(z)$. Setting $z=1$ yields the final assertion.
\end{proof}

\begin{corollary}
\label{cor:count-extreme-bases}
The numbers of metric bases and upper bases of $G$ are, respectively, the coefficients of
\(z^{\dim(G)}\text{ and }z^{\dim^{+}(G)}\) in $\mathfrak M_G(z)$.
\end{corollary}

For graphs with large twin classes, this formulation reduces the vertex-level enumeration to the corresponding transversal problem on $\mathcal K(G)$, followed by the independent choices of omitted vertices.

\section{Structural Consequences}\label{sec:consequences}

The dimension formulas immediately identify a natural class for which the activation clutter is empty.

\begin{definition}\label{def:core-resolved}
A graph $G$ is \emph{core-resolved} if the map $i\mapsto\sigma(i)$ is injective; equivalently, distinct distance-similarity classes have distinct non-singleton core profiles.
\end{definition}

\begin{theorem}\label{thm:core-resolved}
For a finite simple connected graph $G$, the following are equivalent.
\begin{enumerate}[label=\textnormal{(\roman*)}]
\item $G$ is core-resolved,
\item $\mathcal K(G)=\varnothing$.
\end{enumerate}
In this case, $\dim(G)=\dim^{+}(G)=b(G)=|V(G)|-q$.
\end{theorem}

\begin{proof}
If $G$ is core-resolved, then no core collision occurs. Therefore $\mathcal H_{\rm act}(G)$ has no edges, and so $\mathcal K(G)=\varnothing$.

Conversely, suppose that $\mathcal K(G)=\varnothing$. If $\sigma(i)=\sigma(j)$ for some distinct $i,j$, then $F_{ij}$ is an edge of $\mathcal H_{\rm act}(G)$. Since the edge family is finite, some inclusion-minimal activation support would remain in $\mathcal K(G)$, a contradiction. Thus $\sigma$ is injective, and $G$ is core-resolved.

The stated dimension formula now follows from Corollary~\ref{cor:dimension-formulas}.
\end{proof}

\begin{theorem}
\label{thm:extremal-regimes}
Let $G$ be a finite simple connected graph.
\begin{enumerate}[label=\textnormal{(\roman*)}]
\item If $\mathsf U=\varnothing$, then $\mathcal K(G)=\varnothing$ and \(\dim(G)=\dim^{+}(G)=|V(G)|-q\).

\item If $\mathsf N=\varnothing$, then $G$ is twin-free and $b(G)=0$, and, after identifying each singleton class with its vertex, $F_{uv}=R_G(u,v)$ for every pair of distinct vertices $u,v$. Then $\mathcal K(G)$ is the clutter of inclusion-minimal resolving neighborhoods of $G$.
\end{enumerate}
\end{theorem}

\begin{proof}
First, assume that $\mathsf U=\varnothing$. If a core collision $\{i,j\}$ existed, then $D(i,j)=\varnothing$, so $F_{ij}=\{i,j\}$, contradicting Theorem~\ref{thm:min-edge-three}. Thus there are no core collisions and $\mathcal K(G)=\varnothing$. Corollary~\ref{cor:dimension-formulas} therefore gives
\[
\dim(G)=\dim^{+}(G)=b(G)=|V(G)|-q.
\]

Now, suppose that $\mathsf N=\varnothing$. Then every distance-similarity class is a singleton, so $b(G)=0$ and every core profile is empty. Thus every pair of distinct vertices $u,v$ is a core collision. For $x\notin\{u,v\}$,
\[
x\in D(u,v)\quad\Longleftrightarrow\quad d(x,u)\neq d(x,v).
\]
Since $u,v\in R_G(u,v)$, it follows that $F_{uv}=R_G(u,v)$. Hence $\mathcal H_{\rm act}(G)$ is exactly the resolving-neighborhood hypergraph of $G$, and $\mathcal K(G)$ consists of its inclusion-minimal edges.
\end{proof}

Assume that $\mathsf U=\{s\}$. On $\mathsf N$, define $i\equiv j$ if $\sigma(i)=\sigma(j)$, and let $B_1,\ldots,B_t$ be the equivalence classes of size at least two. Set
\[
c(G)=\sum_{\ell=1}^{t}\bigl(|B_\ell|-1\bigr).
\]

\begin{theorem}
\label{thm:one-singleton}
Let $G$ be a finite simple connected graph with $\mathsf U=\{s\}$. If $c(G)=0$, then $\mathcal K(G)=\varnothing$ and $\dim(G)=\dim^{+}(G)=b(G)$.

If $c(G)\geq1$, then $\mathcal K(G)=\bigl\{\{s,i,j\}: i,j\in B_\ell,\ i\neq j,\ 1\leq\ell\leq t\bigr\}$. Its minimal transversals are $\{s\}$ and the sets $\displaystyle \bigcup_{\ell=1}^{t}(B_\ell\setminus\{x_\ell\})$, where $x_\ell\in B_\ell$. Consequently, $\dim(G)=b(G)+1$ and $\dim^{+}(G)=b(G)+c(G)$.

In particular, $\dim(G)=\dim^{+}(G)$ if and only if $c(G)\leq1$.
\end{theorem}

\begin{proof}
The singleton index $s$ cannot form a core collision with any $i\in\mathsf N$. Indeed, if $\sigma(s)=\sigma(i)$, then $D(s,i)=\varnothing$, since $s$ is the only singleton index and hence $F_{si}=\{s,i\}$, contradicting Theorem~\ref{thm:min-edge-three}.

Thus every core collision consists of two distinct indices $i,j\in\mathsf N$ with $\sigma(i)=\sigma(j)$, so $i$ and $j$ lie in the same block $B_\ell$. For such a pair, the only possible element of $D(i,j)$ is $s$. Since Theorem~\ref{thm:min-edge-three} gives $D(i,j)\neq\varnothing$, we have $D(i,j)=\{s\}$ and therefore $F_{ij}=\{s,i,j\}.$ This gives the stated description of $\mathcal K(G)$. In particular, $c(G)=0$ exactly when no core collision occurs, in which case $\mathcal K(G)=\varnothing$ and Corollary~\ref{cor:dimension-formulas} yields $\dim(G)=\dim^{+}(G)=b(G)$.

Now, suppose that $c(G)\geq1$. The set $\{s\}$ meets every edge of $\mathcal K(G)$ and is therefore a minimal transversal. Let $T$ be a minimal transversal with $s\notin T$. For each $\ell$, the set $T\cap B_\ell$ must meet every two-element subset of $B_\ell$, so at most one element of $B_\ell$ may be omitted. Minimality forces exactly one omission from each block. Thus
\[
T=\bigcup_{\ell=1}^{t}\bigl(B_\ell\setminus\{x_\ell\}\bigr)
\]
for some $x_\ell\in B_\ell$, and every set of this form is a minimal transversal.

The minimal transversals therefore have cardinalities $1$ and $c(G)$. Corollary~\ref{cor:dimension-formulas} gives
\[
\dim(G)=b(G)+1,\qquad \dim^{+}(G)=b(G)+c(G),
\]
from which the equality criterion follows.
\end{proof}
For $\mathcal K(G)\neq\varnothing$, let $\rho(G)=\min\{|E|:E\in\mathcal K(G)\}$.

\begin{theorem}
\label{thm:defect-bound}
If $\mathcal K(G)\neq\varnothing$, then
$1\leq \tau(\mathcal K(G))\leq \tau^{+}(\mathcal K(G))\leq h(G)-\rho(G)+1.$ 
Consequently, $\dim^{+}(G)-\dim(G)\leq h(G)-\rho(G)\leq h(G)-3$. In particular, $\dim(G)=\dim^{+}(G)$ whenever $h(G)=\rho(G)$.
\end{theorem}

\begin{proof}
Let $T$ be a minimal transversal of $\mathcal K(G)$. For each $x\in T$, minimality provides an edge $E_x\in\mathcal K(G)$ such that $E_x\cap T=\{x\}$. Since $|E_x|\geq\rho(G)$, at least $\rho(G)-1$ vertices of $E_x$ lie in $X(G)\setminus T$. Therefore $|T|\leq h(G)-\rho(G)+1.$ Taking the maximum over all minimal transversals gives $\tau^{+}(\mathcal K(G))\leq h(G)-\rho(G)+1.$ Since $\mathcal K(G)$ is nonempty, $1\leq\tau(\mathcal K(G))\leq\tau^{+}(\mathcal K(G))$.

By Corollary~\ref{cor:dimension-formulas}, we have
$\dim^{+}(G)-\dim(G)=\tau^{+}(\mathcal K(G))-\tau(\mathcal K(G)).$

Using $\tau(\mathcal K(G))\geq1$ yields $\dim^{+}(G)-\dim(G)\leq h(G)-\rho(G)$. Finally, Theorem~\ref{thm:min-edge-three} gives $\rho(G)\geq3$, and hence $\dim^{+}(G)-\dim(G)\leq h(G)-3$.
\end{proof}

Since every nonempty $\mathcal K(G)$ has an edge of size at least $3$, $h(G)\leq3$ forces $\dim(G)=\dim^{+}(G)$.  Hence $h(G)=4$ is the first effective-kernel order at which a nonzero gap can occur.

\begin{lemma}\label{lem:three-edge-obstruction}
Let $G$ be a finite simple connected graph with $h(G)=4$.  Then $\mathcal K(G)$ cannot consist of exactly three of the four $3$-subsets of $X(G)$.
\end{lemma}
\begin{proof}
First, suppose that $F_{ij}=\{i,j,k\}$.  Then $D(i,j)=\{k\}$, so $k\in\mathsf U$.  Choose $u_i\in C_i$ and $u_j\in C_j$, and write $C_k=\{u_k\}$. Since $\sigma(i)=\sigma(j)$, no vertex in a non-singleton class distinguishes $u_i$ and $u_j$, while among the singleton classes only $C_k$ does.  Therefore $R_G(u_i,u_j)=\{u_i,u_j,u_k\}.$

We first record two consequences.  First, $d(u_i,u_j)\leq2$.  Otherwise a shortest $u_i$--$u_j$ path would contain at least two internal vertices distinguishing its ends, which is impossible.

Second, $u_k$ is adjacent to exactly one of $u_i$ and $u_j$.  In fact, after interchanging $i$ and $j$ if necessary, suppose that $d(u_k,u_i)<d(u_k,u_j)$.  If $d(u_k,u_i)\geq2$, let $v$ be the neighbour of $u_k$ on a shortest $u_k$--$u_i$ path.  Then $v\notin R_G(u_i,u_j)$ and therefore $d(v,u_i)=d(v,u_j)$.  Thus it follows that
\[
d(u_k,u_j)\leq1+d(v,u_j)
            =1+d(v,u_i)
            =d(u_k,u_i),
\]
a contradiction.  Thus $d(u_k,u_i)=1$, whereas $d(u_k,u_j)>1$.

Now, contrary to the assertion, assume that $\mathcal K(G)$ consists of exactly three $3$-subsets of $X(G)$.  After relabelling,
$\mathcal K(G)
 =\bigl\{\{1,2,3\},\{1,2,4\},\{1,3,4\}\bigr\}.$
For each of these edges, call the element belonging to $D(i,j)$ its \emph{witness}, the other two elements form the collision pair. A collision pair determines its activation support uniquely.

For the three edges, record the witnesses in the order $\{1,2,3\},\{1,2,4\},\{1,3,4\}$.  There are initially $3^3$ possible witness assignments.  A fixed collision pair determines a unique activation support, so assignments producing the same collision pair with two different supports are excluded.  Modulo the natural permutations of $2,3,4$, the remaining assignments reduce to
\[
(1,1,1), ~(1,1,3),~ (1,2,4),~ (1,4,4),~ (2,4,3).
\]
Three of these are immediately impossible from the preceding adjacency observation.

For $(1,1,1)$, the vertex $1$ would have to be adjacent to exactly one vertex in each of the pairs $\{2,3\}$, $\{2,4\}$ and $\{3,4\}$, which is impossible.

For $(1,4,4)$, the collision pairs are $\{2,3\}$, $\{1,2\}$ and $\{1,3\}$.  Since the fourth vertex has equal adjacency to the two members of a collision pair, the last two supports give
\[
u_3u_1\in E(G)\text{ if and only if } u_3u_2\in E(G), \text{ and }
u_2u_1\in E(G)\text{ if and only if } u_2u_3\in E(G).
\]
Thus $u_1$ has the same adjacency to $u_2$ and $u_3$, contrary to the fact that $1$ is the witness for the collision pair $\{2,3\}$.

For $(2,4,3)$, the collision pairs are $\{1,3\}$, $\{1,2\}$ and $\{1,4\}$.  Writing adjacency as $0$ or $1$, the conditions that the fourth vertex has equal adjacency to each collision pair give
\[
a_{13}=a_{23},
a_{12}=a_{24},
a_{14}=a_{34},
\]
where $a_{rs}$ denotes the adjacency of $u_r$ and $u_s$.  The witness conditions then require $a_{12},a_{13},a_{14}$ to be pairwise distinct, which is impossible for three binary values.

It remains to consider the two possible configurations
\[
F_{23}=\{1,2,3\},
F_{24}=\{1,2,4\},
F_{14}=\{1,3,4\},                         \tag{A}
\]
and
\[
F_{23}=\{1,2,3\},
F_{14}=\{1,2,4\},
F_{13}=\{1,3,4\}.                         \tag{B}
\]

Consider \textnormal{(A)}.  Choose representatives $u_r\in C_r$, using the unique representative when $r$ is a singleton index.  From
\[
R_G(u_2,u_3)=\{u_1,u_2,u_3\},
R_G(u_2,u_4)=\{u_1,u_2,u_4\},
\]
we obtain
\[
d(u_2,u_3)=d(u_2,u_4)=d(u_3,u_4).
\]
Moreover, since $u_2\notin R_G(u_1,u_4)$, we have $d(u_1,u_2)=d(u_2,u_4)$.  Put this common value equal to $a$, and set $b=d(u_1,u_3)$ and $c=d(u_1,u_4)$.  Since $u_1$ is the witness for both $\{2,3\}$ and $\{2,4\}$, we have $a\neq b$ and $a\neq c$. Also $a\leq2$ and $c\leq2$, because they are distances between collision pairs occurring in three-element activation supports. Hence $\{a,c\}=\{1,2\}$.

If $a=1$, then $b\leq d(u_1,u_2)+d(u_2,u_3)=2$, and $b\neq a$, so $b=2=c$. If $a=2$, then $c=1$; since $u_3$ is the witness for the collision pair $\{1,4\}$ and $d(u_3,u_4)=a=2$, the adjacency observation above gives $b=1=c$.  Thus $b=c$ in either case.

Therefoe it follows that $u_3$ and $u_4$ have equal distances from $u_1$ and $u_2$.  Every other vertex has equal distances from $u_3$ and $u_4$ by the two resolving-neighborhood equalities above.  Hence $u_3$ and $u_4$ are distance similar, contrary to $C_3\neq C_4$.

Now, consider \textnormal{(B)}.  The three resolving neighborhoods give
\[
d(u_1,u_2)=d(u_2,u_3)\text{ and } d(u_1,u_3)=d(u_2,u_4)=d(u_3,u_4).
\]
Since $u_1$ is the witness for $\{2,3\}$, these two common values are distinct.  Since $u_4$ is the witness for $\{1,3\}$, $d(u_1,u_4)\neq d(u_3,u_4)$.  The three distances $d(u_2,u_3)$, $d(u_1,u_3)$ and $d(u_1,u_4)$ are distances between collision pairs occurring in three-element supports and hence belong to $\{1,2\}$.  Thus
\[
d(u_1,u_4)=d(u_2,u_3)=d(u_1,u_2).
\]

The collision pairs in \textnormal{(B)} show that
$\sigma(2)=\sigma(3)=\sigma(1)=\sigma(4)$, 
so that $\{2,4\}$ is also a core collision.  Its activation support $F_{24}$ therefore exists.  The index $1$ is a singleton, but the last displayed equality shows that it does not distinguish $C_2$ and $C_4$.  Thus $1\notin D(2,4)
\qquad\text{and therefore}\qquad
1\notin F_{24}.$

Every activation support contains an inclusion-minimal activation support and hence contains some edge of $\mathcal K(G)$.  But each of the three assumed edges of $\mathcal K(G)$ contains $1$, whereas $F_{24}$ does not.  No edge of $\mathcal K(G)$ can therefore be contained in $F_{24}$, a contradiction.

Both remaining configurations are impossible.  Hence $\mathcal K(G)$ cannot consist of exactly three of the four $3$-subsets of a $4$-element effective kernel.
\end{proof}

\begin{theorem}\label{thm:h4-classification}
Suppose $h(G)=4$.  Up to relabelling of the effective kernel vertices, exactly one of the following occurs:
\begin{enumerate}[label=\textnormal{(\roman*)}]
\item $\mathcal K(G)=\{\{1,2,3,4\}\}$;
\item $\mathcal K(G)=\{\{1,2,3\},\{1,2,4\}\}$;
\item $\mathcal K(G)=\{\{1,2,3\},\{1,2,4\},\{1,3,4\},\{2,3,4\}\}$.
\end{enumerate}
In cases \textnormal{(i)} and \textnormal{(iii)}, $\dim(G)=\dim^{+}(G)$, while in case \textnormal{(ii)}, $\dim^{+}(G)=\dim(G)+1$.
\end{theorem}

\begin{proof}
By Theorem~\ref{thm:min-edge-three}, every edge of $\mathcal K(G)$ has size at least $3$.  Since $|X(G)|=4$, its edges therefore have size $3$ or $4$.

If $\mathcal K(G)$ contains the $4$-set $X(G)$, then it contains no $3$-edge, since $\mathcal K(G)$ is a clutter.  This gives \textnormal{(i)}.  Otherwise every edge has size $3$.  Since their union is $X(G)$, at least two distinct $3$-edges occur; up to relabelling, these are $\{1,2,3\}$ and $\{1,2,4\}$.  There are four $3$-subsets of $X(G)$, and Lemma~\ref{lem:three-edge-obstruction} excludes the case of exactly three.  Hence either precisely two occur, giving \textnormal{(ii)}, or all four occur, giving \textnormal{(iii)}.

In \textnormal{(i)}, every minimal transversal is a singleton, so $\tau=\tau^{+}=1$.  In \textnormal{(ii)}, the minimal transversals are $\{1\}$, $\{2\}$ and $\{3,4\}$, and hence $\tau=1$ and $\tau^{+}=2$.  In \textnormal{(iii)}, the minimal transversals are precisely the $2$-subsets of $X(G)$, so $\tau=\tau^{+}=2$. Applying Corollary~\ref{cor:dimension-formulas} gives the corresponding statements for $\dim(G)$ and $\dim^{+}(G)$.
\end{proof}

The preceding results describe several structural situations in which the activation clutter is unmixed or mixed. Now, we give a criterion that applies to every finite simple connected graph.

\begin{definition}
Let $G$ be a finite simple connected graph and let
$X=X(G)$. A set $I\subseteq X$ is called an \emph{omission set} if
for every pair of distinct indices $i,j\in I$ with
$\sigma(i)=\sigma(j)$, there exists a singleton index
$k\in\mathsf U\setminus I$ such that
\[
d(C_k,C_i)\neq d(C_k,C_j).
\]
Equivalently,
\[
D(i,j)\setminus I\neq\varnothing
\]
for every core collision $\{i,j\}\subseteq I$.
\end{definition}

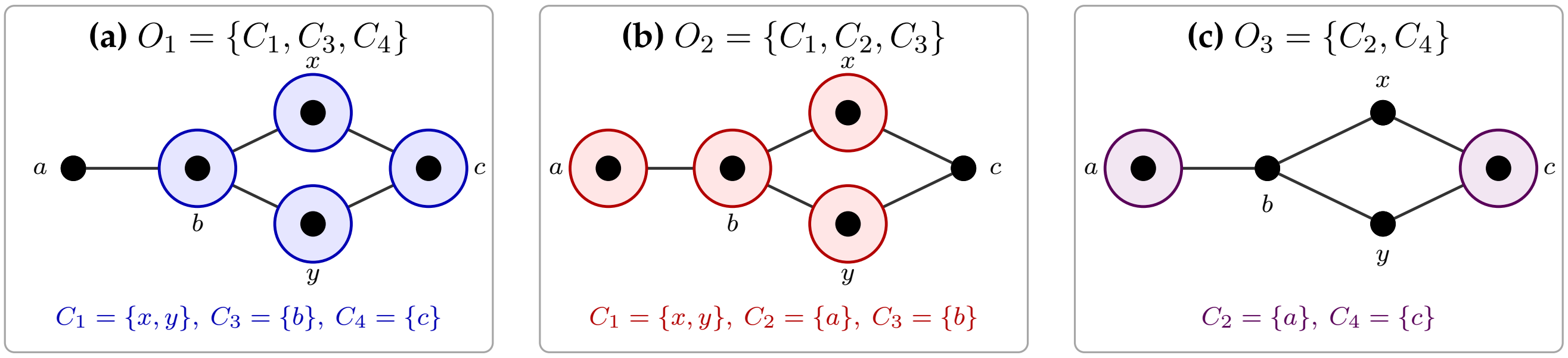
\begin{figure}[ht]
\centering
\begin{tikzpicture}[scale=0.95,
    x=1cm,
    y=1cm,
    dot/.style={
        circle,
        fill=black,
        draw=black,
        inner sep=2.7pt
    },
    haloA/.style={
        circle,
        draw=blue!70!black,
        fill=blue!10,
        minimum size=8.5mm,
        inner sep=0pt,
        line width=.9pt
    },
    haloB/.style={
        circle,
        draw=red!70!black,
        fill=red!10,
        minimum size=8.5mm,
        inner sep=0pt,
        line width=.9pt
    },
    haloC/.style={
        circle,
        draw=violet!70!black,
        fill=violet!10,
        minimum size=8.5mm,
        inner sep=0pt,
        line width=.9pt
    },
    edge/.style={
        draw=black!80,
        line width=.9pt
    },
    panel/.style={
        draw=black!35,
        rounded corners=3pt,
        line width=.6pt
    },
    title/.style={
        font=\small\bfseries
    },
    note/.style={
        font=\scriptsize,
        align=center
    },
    lab/.style={
        font=\scriptsize
    }
]

\begin{scope}[shift={(0,0)}]
\draw[panel] (-0.8,-1.35) rectangle (4.9,2.7);
\node[title] at (2.05,2.32) {(a) $O_1=\{C_1,C_3,C_4\}$};

\node[dot] (a1) at (0.00,0.80) {};
\node[dot] (b1) at (1.45,0.80) {};
\node[dot] (x1) at (2.80,1.45) {};
\node[dot] (y1) at (2.80,0.15) {};
\node[dot] (c1) at (4.15,0.80) {};

\draw[edge] (a1)--(b1);
\draw[edge] (b1)--(x1);
\draw[edge] (b1)--(y1);
\draw[edge] (c1)--(x1);
\draw[edge] (c1)--(y1);

\node[haloA] at (b1) {};
\node[haloA] at (x1) {};
\node[haloA] at (y1) {};
\node[haloA] at (c1) {};

\node[dot] at (a1) {};
\node[dot] at (b1) {};
\node[dot] at (x1) {};
\node[dot] at (y1) {};
\node[dot] at (c1) {};

\node[lab,left=0pt of a1] {$a$};
\node[lab,below=6pt of b1] {$b$};
\node[lab,above=6pt of x1] {$x$};
\node[lab,below=6pt of y1] {$y$};
\node[lab,right=6pt of c1] {$c$};

\node[note,text=blue!70!black] at (2.05,-0.95)
{$C_1=\{x,y\},\ C_3=\{b\},\ C_4=\{c\}$};
\end{scope}

\begin{scope}[shift={(6.25,0)}]
\draw[panel] (-0.8,-1.35) rectangle (4.9,2.7);
\node[title] at (2.05,2.32) {(b) $O_2=\{C_1,C_2,C_3\}$};

\node[dot] (a2) at (0.00,0.80) {};
\node[dot] (b2) at (1.45,0.80) {};
\node[dot] (x2) at (2.80,1.45) {};
\node[dot] (y2) at (2.80,0.15) {};
\node[dot] (c2) at (4.15,0.80) {};

\draw[edge] (a2)--(b2);
\draw[edge] (b2)--(x2);
\draw[edge] (b2)--(y2);
\draw[edge] (c2)--(x2);
\draw[edge] (c2)--(y2);

\node[haloB] at (a2) {};
\node[haloB] at (b2) {};
\node[haloB] at (x2) {};
\node[haloB] at (y2) {};

\node[dot] at (a2) {};
\node[dot] at (b2) {};
\node[dot] at (x2) {};
\node[dot] at (y2) {};
\node[dot] at (c2) {};

\node[lab,left=6pt of a2] {$a$};
\node[lab,below=6pt of b2] {$b$};
\node[lab,above=6pt of x2] {$x$};
\node[lab,below=6pt of y2] {$y$};
\node[lab,right=0pt of c2] {$c$};

\node[note,text=red!70!black] at (2.05,-0.95)
{$C_1=\{x,y\},\ C_2=\{a\},\ C_3=\{b\}$};
\end{scope}

\begin{scope}[shift={(12.5,0)}]
\draw[panel] (-0.8,-1.35) rectangle (4.9,2.7);
\node[title] at (2.05,2.32) {(c) $O_3=\{C_2,C_4\}$};

\node[dot] (a3) at (0.00,0.80) {};
\node[dot] (b3) at (1.45,0.80) {};
\node[dot] (x3) at (2.80,1.45) {};
\node[dot] (y3) at (2.80,0.15) {};
\node[dot] (c3) at (4.15,0.80) {};

\draw[edge] (a3)--(b3);
\draw[edge] (b3)--(x3);
\draw[edge] (b3)--(y3);
\draw[edge] (c3)--(x3);
\draw[edge] (c3)--(y3);

\node[haloC] at (a3) {};
\node[haloC] at (c3) {};

\node[dot] at (a3) {};
\node[dot] at (b3) {};
\node[dot] at (x3) {};
\node[dot] at (y3) {};
\node[dot] at (c3) {};

\node[lab,left=6pt of a3] {$a$};
\node[lab,below=0pt of b3] {$b$};
\node[lab,above=0pt of x3] {$x$};
\node[lab,below=0pt of y3] {$y$};
\node[lab,right=6pt of c3] {$c$};

\node[note,text=violet!70!black] at (2.05,-0.95)
{$C_2=\{a\},\ C_4=\{c\}$};
\end{scope}

\end{tikzpicture}
\caption{The maximal omission sets of $G_0$.}
\label{fig:omission-sets}
\end{figure}

\begin{example}\label{ex:omission-sets}
Let $G_0$ be the graph with $V(G_0)=\{a,b,c,x,y\}$ and $E(G_0)=\{ab,bx,by,cx,cy\}$. Its distance-similarity classes are $C_1=\{x,y\}$, $C_2=\{a\}$, $C_3=\{b\}$ and $C_4=\{c\}$. Viewing the activation clutter on the class set $\{C_1,C_2,C_3,C_4\}$, we have
\[
\mathcal K(G_0)=\bigl\{\{C_1,C_2,C_4\},\{C_2,C_3,C_4\}\bigr\}.
\]

The maximal omission sets are
\[
O_1=\{C_1,C_3,C_4\},\qquad O_2=\{C_1,C_2,C_3\},\qquad O_3=\{C_2,C_4\}.
\]
These are shown in Figure~\ref{fig:omission-sets}. In each panel, the highlighted vertices are precisely those lying in the classes belonging to the displayed omission set.

Since $|O_1|=|O_2|=3$ and $|O_3|=2$, the maximal omission sets do not all have the same cardinality, and hence $\mathcal K(G_0)$ is mixed. Their complements, namely $\{C_2\}$, $\{C_4\}$ and $\{C_1,C_3\}$, are the minimal transversals of $\mathcal K(G_0)$. Thus $\tau(\mathcal K(G_0))=1$ and $\tau^{+}(\mathcal K(G_0))=2$.

Since $C_1=\{x,y\}$ is the only non-singleton class, $b(G_0)=1$. Therefore $\dim(G_0)=2$ and $\dim^{+}(G_0)=3$. The metric bases are $\{a,x\}$, $\{a,y\}$, $\{c,x\}$ and $\{c,y\}$, while the unique upper basis is $\{b,x,y\}$. Thus the different cardinalities of the maximal omission sets correspond exactly to the difference between the metric and upper dimensions.
\end{example}

\begin{theorem}
\label{thm:omission-criterion}
Let $G$ be a finite simple connected graph. Then
$\mathcal K(G)$ is unmixed if and only if all maximal omission sets
have the same cardinality.
\end{theorem}
\begin{proof}
Put $X=X(G)$. We first note that a set $I\subseteq X$ is an omission
set precisely when it contains no edge of $\mathcal K(G)$.

In fact, $I$ is not an omission set if and only if there is a core
collision $\{i,j\}\subseteq I$ for which no singleton index outside
$I$ distinguishes $C_i$ and $C_j$. Equivalently,
$D(i,j)\subseteq I$, and thus 
\[
F_{ij}=\{i,j\}\cup D(i,j)\subseteq I.
\]
Every activation support contains an inclusion-minimal activation
support, while the latter are exactly the edges of $\mathcal K(G)$.
Thus $I$ is an omission set if and only if it contains no edge of
$\mathcal K(G)$.

It follows that $I$ is a maximal omission set exactly when
$X\setminus I$ is a minimal transversal of $\mathcal K(G)$. Since $|X\setminus I|=|X|-|I|,$ 
the minimal transversals of $\mathcal K(G)$ all have the same
cardinality if and only if the maximal omission sets all have the same
cardinality. Therefore $\mathcal K(G)$ is unmixed if and only if all
maximal omission sets have the same cardinality.
\end{proof}
\begin{corollary}
Let $G$ be a finite simple connected graph. Then the following are equivalent:
\begin{enumerate}[label=\textnormal{(\roman*)}]
\item $\dim(G)=\dim^{+}(G)$;
\item $\mathcal K(G)$ is unmixed;
\item all maximal omission sets have the same cardinality.
\end{enumerate}
\end{corollary}
A \emph{twin template} is the distance-similarity quotient of a connected graph together with the true/false type of each non-singleton class and the designation of its singleton classes.  A realization preserves the quotient adjacency and class types, allows each non-singleton class to have arbitrary cardinality at least two, and retains the prescribed distance-similarity classes.

\begin{theorem}\label{thm:multiplicity-invariance}
Let $T$ be a connected twin template with singleton index set $\mathsf U$, non-singleton index set $\mathsf N$, and activation clutter $\mathcal K_T$. For a multiplicity vector $\displaystyle \mathbf m=(m_i)_{i\in\mathsf N}$ with $m_i\geq2$, let $G(\mathbf m)$ be the corresponding realization. Then $\displaystyle \mathcal K(G(\mathbf m))=\mathcal K_T$, $\displaystyle \dim(G(\mathbf m))=\sum_{i\in\mathsf N}(m_i-1)+\tau(\mathcal K_T)$, and $\displaystyle \dim^{+}(G(\mathbf m))=\sum_{i\in\mathsf N}(m_i-1)+\tau^{+}(\mathcal K_T)$. Moreover,
\[
\mathfrak M_{G(\mathbf m)}(z)=z^{\sum_{i\in\mathsf N}(m_i-1)}
\sum_{A\in\operatorname{Tr}_{\min}(\mathcal K_T)}
\left(\prod_{i\in\mathsf N\setminus A}m_i\right)z^{|A|}.
\]
In particular, $\dim^{+}(G(\mathbf m))-\dim(G(\mathbf m))=\tau^{+}(\mathcal K_T)-\tau(\mathcal K_T)$, so the dimension gap depends only on $T$.
\end{theorem}
\begin{proof}
The template $T$ determines the inter-class distances, the singleton classes, and the true- or false-twin type of each non-singleton class. Hence the core profiles $\sigma(i)$, and therefore the core collisions, the sets $D(i,j)$ and the activation supports $F_{ij}$, are independent of the multiplicities. Thus $\mathcal K(G(\mathbf m))=\mathcal K_T$.

Since $b(G(\mathbf m))=\sum_{i\in\mathsf N}(m_i-1)$, the dimension formulas follow from Corollary~\ref{cor:dimension-formulas}, and the formula for $\mathfrak M_{G(\mathbf m)}(z)$ follows from Theorem~\ref{thm:enumerator}. The formula for the dimension gap is immediate.
\end{proof}
The reduction also gives an algorithm parameterized by the effective kernel order.

\begin{theorem}
\label{thm:algorithm}
Let $G$ be a connected graph and let $h=h(G)$. Then, in polynomial time, $G$ can be reduced to its activation clutter $\mathcal K(G)$ on $h$ vertices, with $|\mathcal K(G)|\leq \binom{h}{2},$ 
such that $\dim(G)=b(G)+\tau(\mathcal K(G))$ and $
\dim^{+}(G)=b(G)+\tau^{+}(\mathcal K(G)).$ 
If $\mathcal K(G)\neq\varnothing$ and $\rho=\rho(G)$, then every minimal transversal of $\mathcal K(G)$ has cardinality at most $h-\rho+1$. Consequently, $\dim(G)$, $\dim^{+}(G)$, and the equality $\dim(G)=\dim^{+}(G)$ can be determined by examining at most
\[
\sum_{r=1}^{h-\rho+1}\binom{h}{r}
\]
subsets of $X(G)$. In particular, since $\rho\geq3$, at most $2^h-h-2$ subsets need be considered.
\end{theorem}

\begin{theorem}
\label{thm:algorithm}
Let $G$ be a connected graph. The activation clutter $\mathcal K(G)$ can be constructed in polynomial time. If $\mathcal K(G)\neq\varnothing$, put $h=h(G)$ and $\rho=\rho(G)$. Then $\dim(G)$ and $\dim^{+}(G)$ can be determined by checking at most
\[
\sum_{r=1}^{h-\rho+1}\binom{h}{r}
\]
subsets of $X(G)$. In particular, since $\rho\geq3$, at most $2^h-h-2$ subsets need be considered. If $\mathcal K(G)=\varnothing$, then $\dim(G)=\dim^{+}(G)=b(G)$.
\end{theorem}

\begin{proof}
All pairwise distances and hence the distance-similarity classes, core profiles and activation supports, can be obtained in polynomial time. Removing repeated supports and those properly containing another support gives $\mathcal K(G)$.

Suppose that $\mathcal K(G)\neq\varnothing$ and let $X=X(G)$. Every minimal transversal of $\mathcal K(G)$ is contained in $X$. Moreover, Theorem~\ref{thm:defect-bound} gives $|T|\leq h-\rho+1 $ for every minimal transversal $T$. It is therefore enough to examine the subsets of $X$ having cardinality at most $h-\rho+1$. Their number is
\[
\sum_{r=1}^{h-\rho+1}\binom{h}{r}.
\]
Testing these subsets determines $\tau(\mathcal K(G))$ and $\tau^{+}(\mathcal K(G))$, and Corollary~\ref{cor:dimension-formulas} then gives $\dim(G)$ and $\dim^{+}(G)$.

Finally, $\rho\geq3$ by Theorem~\ref{thm:min-edge-three}, so that
\[
\sum_{r=1}^{h-\rho+1}\binom{h}{r}
\leq
\sum_{r=1}^{h-2}\binom{h}{r}
=
2^h-h-2.
\]
If $\mathcal K(G)=\varnothing$, the conclusion follows directly from Corollary~\ref{cor:dimension-formulas}.
\end{proof}

After the same preprocessing, Theorem~\ref{thm:compression} also gives all resolving and minimal resolving sets from the transversals and minimal transversals of $\mathcal K(G)$, together with the independent choices of omitted vertices in the inactive non-singleton classes.

\medskip
\noindent\textbf{Computational verification.}
We tested the compression framework on all connected unlabeled graphs of orders $2$ through $7$ in the NetworkX graph atlas \cite{Hagberg2008}. For each graph, the resolving and minimal resolving sets were computed directly and compared with those obtained from the activation clutter $\mathcal K(G)$. In every case, the dimension formulas in Corollary~\ref{cor:dimension-formulas} and the enumerating identities in Theorem~\ref{thm:enumerator} agreed with the direct computation. The results are summarized in Table~\ref{tab:computational-verification}.

\begin{table}[ht]
\centering
\small
\begin{tabular}{c|r|r|r|r|r}
$n$ & connected graphs & $\dim=\dim^+$ &
$\mathcal K\neq\varnothing$ & max. gap & max. $h$\\
\hline
2 & 1   & 1   & 0   & 0 & 0\\
3 & 2   & 2   & 0   & 0 & 0\\
4 & 6   & 5   & 2   & 1 & 4\\
5 & 21  & 17  & 12  & 1 & 5\\
6 & 112 & 69  & 83  & 1 & 6\\
7 & 853 & 437 & 745 & 2 & 7\\
\hline
Total & 995 & 531 & 842 & 2 & 7
\end{tabular}
\caption{Computational verification for connected unlabeled graphs of orders $2$ through $7$.}
\label{tab:computational-verification}
\end{table}

No inclusion-minimal activation edge of size $1$ or $2$ occurred, in agreement with Theorem~\ref{thm:min-edge-three}. Among the inclusion-minimal activation edges, $1408$ had size $3$, $2133$ had size $4$, $755$ had size $5$, and $23$ had size $6$. For $h=4$, only the three configurations listed in Theorem~\ref{thm:h4-classification} were observed.




\section{Concluding remarks.} The distance-similarity partition separates the forced contribution $b(G)=|V(G)|-q$ from a class-level transversal problem encoded by $\mathcal K(G)$. The twin-compression theorem describes all resolving and minimal resolving sets and yields their size distributions. The structural results for small effective kernels, together with the omission criterion, provide complementary ways to determine when $\mathcal K(G)$ is unmixed and hence when $\dim(G)=\dim^{+}(G)$.\\

\noindent{\bf Conflict of interest.} The authors declare that they have no conflict of interest.\\

\noindent{\bf Data Availibility.} Data sharing is not applicable to this article as no datasets were generated or analyzed
during the current study.\\

\noindent{\bf Funding Declaration.} There was no funding to support this research.

\end{document}